\documentclass[reqno,12pt]{amsart}
\usepackage[utf8]{inputenc}
\usepackage[margin=1.2 in]{geometry}
\usepackage{amsmath,amssymb,amsthm,mathrsfs,mathtools}
\usepackage{xcolor}
\usepackage{cases}
\usepackage{makecell}
\usepackage{tikz}

\usetikzlibrary{patterns}
\usepackage{cite}
\usepackage[colorlinks=true,citecolor=blue, linkcolor=red,urlcolor=blue]{hyperref}
\usepackage{enumitem}
\numberwithin{equation}{section}
\allowdisplaybreaks[2]

\theoremstyle{plain}
 \newtheorem{theorem}{Theorem}[section]
 \newtheorem{proposition}[theorem]{Proposition}
 \newtheorem{lemma}[theorem]{Lemma}

 \theoremstyle{definition}

 \theoremstyle{remark}
 \newtheorem{remark}[theorem]{Remark}

\newcommand{\R}{\mathbb R}
\newcommand{\clin}{C_{\rm lin}}
\newcommand{\D}{\mathcal D}
\newcommand{\ph}{\varphi}
\newcommand{\dd}{\,\mathrm d}

\allowdisplaybreaks[2]

\makeatletter
	\@namedef{subjclassname@2020}{\textup{2020} Mathematics Subject
	Classification}
	\makeatother
\begin{document}
\title[Blow-up and norm inflation for FORQ]{Finite-time blow-up and norm inflation for the FORQ equation}

\author{Jinlu Li}
\address{School of Mathematics and Computer Sciences, Gannan Normal University, Ganzhou 341000, China}
\email{lijinlu@gnnu.edu.cn}

\author{Xing Wu}
\address{College of Artificial Intelligence,
Henan Agricultural University, Zhengzhou 450046, China}
\email{ny2008wx@163.com}

\author{Yanghai Yu}
\address{School of Mathematics and Statistics, Anhui Normal University, Wuhu 241002, China}
\email{yuyanghai214@sina.com}

\author{Shuijin Zhang}
\address{School of Mathematics and Computer Sciences, Gannan Normal University, Ganzhou 341000, China}
\email{zhangshuijin@gnnu.edu.cn}
\begin{abstract}
In this paper, we consider the Cauchy problem for the Fokas--Olver--Rosenau--Qiao equation on the line.
For each $3/2<s<5/2$, we construct smooth compactly supported initial data that converge to zero in $H^s$ and for which the corresponding solutions exhibit norm inflation before finite-time blow-up.
\end{abstract}


\date{\today}
\maketitle
\section{Introduction}
\subsection{The equation and the regularity question}
We consider the Cauchy problem for the Fokas--Olver--Rosenau--Qiao (FORQ) equation on the line
\begin{equation}\label{eq}
 m_t+\partial_x(Em)=0,\qquad E=u^2-u_x^2,\qquad
 m=(1-\partial_x^2)u,\qquad u|_{t=0}=u_0.
\end{equation}
Differentiating the velocity and momentum, we obtain
\[
 E_x=2uu_x-2u_xu_{xx},\qquad m_x=u_x-u_{xxx}.
\]
It follows that
\begin{align*}
 \partial_x(Em)=2u^2u_x-4uu_xu_{xx}+2u_xu_{xx}^2+u^2u_x-u_x^3-u^2u_{xxx}+u_x^2u_{xxx}.
\end{align*}
Substituting this identity into \eqref{eq} yields
\[
 u_t-u_{xxt}+3u^2u_x-u_x^3-4uu_xu_{xx}
 +2u_xu_{xx}^2-u^2u_{xxx}+u_x^2u_{xxx}=0.
\]
This cubic modification of the Camassa--Holm equation arose in the study of integrable hierarchies and Hamiltonian duality \cite{Fokas,Fuchs,OR,Qiao}. Its smooth and peaked solutions exhibit quite different dynamics. We refer to \cite{Gui,Fu} for wave breaking and the Cauchy problem, to \cite{Chang} for peakon dynamics, and to Gao and Liu \cite{Gao} for the Lagrangian description of singularity formation.

One feature of equation \eqref{eq} is that the spatial derivative of the transport velocity depends on the curvature of the solution:
\begin{equation}\label{Ex}
 E_x=2u_x(u-u_{xx})=2u_xm.
\end{equation}
Thus even a small slope can drive rapid compression when paired with a sufficiently large momentum of  opposite sign. The local well-posedness in Sobolev space established by Himonas and Mantzavinos \cite{HM} holds for $s>5/2$, where $H^s(\R)$ controls both factors in \eqref{Ex}. In the range
\[
                         3/2<s<5/2
\]
the slope remains controlled in $L^\infty$, while the momentum need not be. We investigate whether this loss of control can produce arbitrarily large $H^s$ norms in arbitrarily short time, starting from smooth data arbitrarily close to zero.

Several results on the FORQ solution map help distinguish this question from other forms of instability. Himonas and Holliman \cite{HH} constructed non-unique solutions at low regularity. Holmes, Ti\v{g}lay and Thompson \cite{HTT} and Wu and Yu \cite{Wu} studied the failure of uniform continuity in Besov spaces. Such failure concerns pairs of solutions and is compatible with continuity at the origin. Here a single sequence of classical solutions suffices, and all observation times lie strictly inside their smooth lifespans.

At the critical index, Geba \cite{Geba} proved norm inflation in $H^{5/2}(\R)$ using initial data adapted to blow-up criteria. The embedding $H^{5/2}\hookrightarrow H^s$ transfers smallness of the initial data to lower indices, but provides no lower bound for the subsequent $H^s$ norm. Even divergence of $\|u_{xx}\|_\infty$ alone yields no such bound. One needs information on the spatial extent of the large derivatives. This issue also arises in the study of related equations. For critical norm inflation we refer to Guo, Liu, Molinet and Yin \cite{Guo}, and for smooth constructions below the corresponding thresholds to \cite{FW,Rod,GCH}.

\subsection{Main results}
Set $H^\infty=\bigcap_{k\ge0}H^k(\R)$.
\begin{theorem}[Finite-time blow-up]\label{life}
For all sufficiently large $n$, the smooth solution $u_n$ to \eqref{eq}  with initial data \eqref{data} has finite maximal lifespan $T_n^*$. The explicit times in Proposition~\ref{bounds} satisfy
\[
 T_n^-\le T_n^*\le T_n^+,\qquad
 T_n^\pm=\frac{1+O(\rho_n)}{2n\delta_n}.
\]
In particular, $T_n^*\sim \tfrac12 n^{\kappa-1}\to0$ as $n\to\infty$.
\end{theorem}
\begin{theorem}[Norm inflation at the origin]\label{infl}
For every $3/2<s<5/2$ and every $\varepsilon>0$, there exists real-valued initial data $u_0\in C_c^\infty(\R)$ and a time $0<T_0<\varepsilon$ such that the corresponding solution $u(t,x)$ to \eqref{eq} belongs to $C([0,T_0];H^\infty)$ and
\[
 \|u_0\|_{H^s}\le\varepsilon,\qquad \|u(T_0)\|_{H^s}>\varepsilon^{-1}.
\]
\end{theorem}

\begin{remark}
Comparing our results with those in \cite{FW,Rod,GCH}, we employ the two-point estimate in Lemma \ref{two} to replace the moving-interval \(L^p\) norm. This approach allows us to extend the norm inflation result for smooth solutions of Sobolev spaces $H^s$ from the range \(2\leq s<5/2\) to \(3/2<s<5/2\).
\end{remark}

\subsection{Outline of the proof}
The two profiles in \eqref{data} serve different purposes. On $[-q_n,q_n]$, the broad profile sets $-u_{0,n}'$ close to $\delta_n$, while the narrow profile makes $m_{0,n}$ close to $n$. The $H^s$-cost of the latter is $O(nq_n^{5/2-s})=O(1/\log n)$. The restriction $s>3/2$ ensures that one may arrange $nq_n\ll\delta_n\ll1$.

Let $\ph_n$ be the flow of $E_n$ and $J_n=\partial_x\ph_n$. Conservation of momentum yields
\[
 (m_n\circ\ph_n)J_n=m_{0,n},\qquad
 \partial_tJ_n=2(u_{n,x}\circ\ph_n)m_{0,n}.
\]
The second identity predicts loss of invertibility near $(2n\delta_n)^{-1}$. To exploit it prior to blow-up, we must rule out an earlier singularity elsewhere. Section~\ref{sec:data} eatablishes matching global and local comparisons for $\partial_x(u_n-u_{n,x})$. A lifespan bound with an unspecified multiplicative constant would leave open whether substantial compression has occurred at a time of guaranteed existence.

In Section~\ref{sec:infl} we stop at $(1-\eta_n)T_n^-$, where $\rho_n\ll\eta_n\ll1$. The image of the initial interval then has length comparable to $q_n\eta_n$. Its momentum integral is preserved, and $m=v+v_x$ for $v=u-u_x$. Consequently, the endpoint difference of $v$ remains comparable to $nq_n$. A two-point estimate in $H^{s-1}$ converts this difference into the gain $\eta_n^{-(s-3/2)}$. This is the step that captures inflation in the weaker Sobolev norm.

\section{Transport identities and continuation}
Using the Fourier transform, we define the norm
$\|f\|_{H^r}^2=\int_{\R}(1+\xi^2)^r|\widehat f(\xi)|^2\dd\xi$.
Set
\[
 v=u-u_x,\quad w=u+u_x,\quad h=-u_x=(v-w)/2,\quad
 \D=\partial_t+E\partial_x.
\]
Then $E=vw$, $m=v+v_x=w-w_x$, and
\begin{equation}\label{iso}
 \|v\|_{H^r}=\|u\|_{H^{r+1}},\qquad
 \|m\|_{H^r}=\|u\|_{H^{r+2}}.
\end{equation}
Indeed, $\widehat v=(1-i\xi)\widehat u$ and $\widehat m=(1+\xi^2)\widehat u$. Thus
\begin{align*}
 \|v\|_{H^r}^2
 &=\int_{\R}(1+\xi^2)^r|1-i\xi|^2|\widehat u(\xi)|^2\dd\xi
 =\|u\|_{H^{r+1}}^2,\\
 \|m\|_{H^r}^2
 &=\int_{\R}(1+\xi^2)^{r+2}|\widehat u(\xi)|^2\dd\xi
 =\|u\|_{H^{r+2}}^2.
\end{align*}
In particular, an estimate for $v$ in $H^{s-1}$ yields exactly the required estimate for $u$ in $H^s$. In proving the lower bound for the lifespan, we shall also use the following consequence of the local theory.

\begin{lemma}\label{cont}
For $u_0\in H^\infty$, there exists a unique smooth solution $u(t,x)\in C([0,T^*);H^\infty)$ to \eqref{eq} with initial data $u_0$. If $T^*<\infty$, then
$$\limsup_{t\uparrow T^*}\|m(t)\|_{L^\infty}=\infty.$$
\end{lemma}
\begin{proof}
By the local well-posedness result of Himonas and Mantzavinos \cite{HM}, we may first work with the solution in $H^3$. We show that the $H^3$ norm remains bounded on every finite time interval for which the momentum is bounded in $L^\infty$.

Let $K(x)=e^{-|x|}/2$. Since $(1-\partial_x^2)K$ is the Dirac mass at zero, we have $u=K*m$ and $u_x=K'*m$. As $\|K\|_{L^1}=\|K'\|_{L^1}=1$, Young's inequality gives, with $N(t)=\|m(t)\|_{L^\infty}$,
\[
 \|u(t)\|_{L^\infty}\le N(t),\qquad \|u_x(t)\|_{L^\infty}\le N(t),
 \qquad \|E_x(t)\|_{L^\infty}\le2N(t)^2.
\]
Multiplying $m_t+Em_x=-E_xm$ by $m$ and integrating by parts, we get
\begin{align*}
 \frac12\frac {\dd}{\dd t}\|m\|_{L^2}^2
 &=-\frac12\int_\R E\partial_x(m^2)\dd x-\int_\R E_xm^2\dd x\\
 &=-\frac12\int_\R E_xm^2\dd x
 \le N(t)^2\|m\|_{L^2}^2.
\end{align*}
On the other hand, differentiation with respect to $x$ gives
\[
 (m_x)_t+E(m_x)_x=-2E_xm_x-E_{xx}m.
\]
It follows from $u_{xx}=u-m$ that
\[
 E_{xx}=2(u-m)m+2u_xm_x,\qquad
 \D m_x=-6u_xm m_x-2(u-m)m^2.
\]
Consequently,
\begin{align*}
 \frac12\frac {\dd}{\dd t}\|m_x\|_{L^2}^2
 &=\frac12\int_\R E_xm_x^2\dd x-6\int_\R u_xm m_x^2\dd x
 -2\int_\R(u-m)m^2m_x\dd x\\
 &\le 5N(t)^2\|m_x\|_{L^2}^2+4N(t)^2\|m\|_{L^2}\|m_x\|_{L^2}\\
 &\le 7N(t)^2\|m_x\|_{L^2}^2+2N(t)^2\|m\|_{L^2}^2.
\end{align*}
Adding the two inequalities and integrating, we obtain
\begin{equation}\label{Hone}
 \|m(t)\|_{H^1}^2\le\|m_0\|_{H^1}^2
 \exp\left(14\int_0^tN(\tau)^2\dd\tau\right).
\end{equation}

We next verify persistence of higher regularity. For an integer $j\ge2$, set $M_j=\|m\|_{H^j}$. For $1\le k\le j$, we have
\begin{align*}
 \D\partial_x^k m
 &=-\partial_x^k(E_xm)-[\partial_x^k,E]m_x,\\
 [\partial_x^k,E]m_x
 &=\sum_{\ell=1}^k\binom{k}{\ell}
 \partial_x^{\ell-1}E_x\,\partial_x^{k-\ell}m_x .
\end{align*}
The product and commutator estimates (see \cite{BCD}) yields
\begin{align*}
 \|[\partial_x^k,E]m_x\|_{L^2}
 &\le C_j\big(\|E_x\|_{L^\infty} M_j+
               \|E_x\|_{H^{j-1}}\|m_x\|_{L^\infty}\big),\\
 \|E_xm\|_{H^j}
 &\le C_j\big(\|u_x\|_{L^\infty} N(t) M_j+N(t)^2\|u_x\|_{H^j}\big)
 \le C_jN(t)^2M_j .
\end{align*}
Indeed, $E_xm=2u_xm^2$ and $|\xi|/(1+\xi^2)\le1$. Similarly,
$\|E_x\|_{H^{j-1}}\le C_jN(t)M_{j-1}$. Since
$\|m_x\|_\infty\le C M_2\le C M_j$, taking the $L^2$ inner products with $\partial_x^km$ and summing yields
\[
 \frac {\dd}{\dd t}M_j^2\le C_jN(t)^2M_j^2 .
\]
We may use here the equivalent integer Sobolev norm obtained by summing the squared derivative norms with binomial weights. Starting from \eqref{Hone}, induction bounds each $M_j$ on a finite interval when $N(t)$ is bounded. If $T^*<\infty$ and $N(t)$  remains bounded, \eqref{iso} would yields a uniform $H^3$ bound. Restarting the local solution at a time sufficiently close to $T^*$ would extend the solution beyond $T^*$, with all higher norms finite. This completes the proof of the lemma.
\end{proof}

The preceding criterion involves $m=v+v_x$. To estimate $v_x$, we  first control $v$ and $h$. We record the integral formulas that allow us to recover $u$ from $v$.
\begin{lemma}\label{inv}
Let $S_\pm=(1\pm\partial_x)^{-1}$. Then
\[
 S_\pm f(x)=\int_0^\infty e^{-y}f(x\mp y)\dd y,\qquad
 \|S_\pm f\|_{L^\infty}\le\|f\|_{L^\infty}.
\]
In particular $u=S_-v$ and $w=2u-v$.
\end{lemma}
\begin{proof}
For $g+g_x=f$, multiplying by $e^x$ yields $(e^xg)'=e^xf$. If $g$ is bounded, integrating from $-\infty$ to $x$ gives
\[
 g(x)=e^{-x}\int_{-\infty}^x e^zf(z)\dd z
     =\int_0^\infty e^{-y}f(x-y)\dd y .
\]
For $g-g_x=f$, integrating $(e^{-x}g)'=-e^{-x}f$ from $x$ to $+\infty$ gives
\[
 g(x)=e^x\int_x^\infty e^{-z}f(z)\dd z
     =\int_0^\infty e^{-y}f(x+y)\dd y .
\]
In either case $|g(x)|\le\|f\|_{L^\infty}\int_0^\infty e^{-y}\dd y=\|f\|_{L^\infty}$. The last assertion follows from $u-u_x=v$ and $u+u_x=2u-v$.
\end{proof}

Although $\D m$ contains a quadratic term in $m$, the equations for $v$ and $w$ can be written with no derivatives on the right-hand side. This cancellation is useful since $\|m_0\|_{L^\infty}$ will tend to infinity.
\begin{lemma}\label{source}
With $M=\|v(t)\|_{L^\infty}$ and $C_0\ge10^4$, one has
\begin{align}
 \D v&=-uv^2+\tfrac23v^3+\tfrac13 S_+(v^3)=:R_v,\label{rv}\\
 \D w&=uw^2-\tfrac23 w^3-\tfrac13 S_-(w^3)=:R_w.\label{rw}
\end{align}
In particular, we have
$$\|R_v\|_{L^\infty}\le2M^3, \qquad  \|R_w\|_{L^\infty}\leq 36M^3, \qquad \|\D h\|_{L^\infty}\le C_0 M^3.$$
\end{lemma}
\begin{proof}
We first compute the equation for $v$. By the product rule,
\begin{align*}
 (1+\partial_x)(v_t+Ev_x)
 &=(v+v_x)_t+E(v+v_x)_x+E_xv_x\\
 &=m_t+Em_x+E_xv_x=-E_x(m-v_x)=-E_xv.
\end{align*}
Since $u_x=u-v$, we have
\[
 E=u^2-(u-v)^2=2uv-v^2,\qquad
 E_xv=2u_xv^2+2uvv_x-2v^2v_x.
\]
Setting $P=uv^2-\frac23v^3$, we find
\begin{align*}
 E_xv-P_x
 &=2u_xv^2+2uvv_x-2v^2v_x
 -(u_xv^2+2uvv_x-2v^2v_x)\\
 &=u_xv^2=(u-v)v^2=P-\tfrac13v^3.
\end{align*}
Thus $(1+\partial_x)(\D v+P)=v^3/3$. Applying $S_+$ to both sides yields \eqref{rv}.

For $w$, the sign of the commutator changes. Indeed,
\begin{align*}
 (1-\partial_x)(w_t+Ew_x)
 &=(w-w_x)_t+E(w-w_x)_x-E_xw_x\\
 &=-E_x(m+w_x)=-E_xw.
\end{align*}
Now $u_x=w-u$, $E=2uw-w^2$. With $Q=uw^2-\frac23w^3$, we obtain
\begin{align*}
 -E_xw+Q_x
 &=-2u_xw^2-2uww_x+2w^2w_x
   +u_xw^2+2uww_x-2w^2w_x\\
 &=-u_xw^2=(u-w)w^2=Q-\tfrac13w^3.
\end{align*}
This proves $(1-\partial_x)(\D w-Q)=-w^3/3$ and hence \eqref{rw}.

Finally, by Lemma~\ref{inv},
\[
 \|u\|_{L^\infty}\le M,\quad \|u_x\|_{L^\infty}=\|u-v\|_{L^\infty}\le2M,
 \quad \|w\|_{L^\infty}\le2\|u\|_{L^\infty}+M\le3M.
\]
Using \eqref{rv} and \eqref{rw} separately, we get
\begin{align*}
 \|R_v\|_{L^\infty}&\le M^3+\tfrac23M^3+\tfrac13M^3=2M^3,\\
 \|R_w\|_{L^\infty}&\le M(3M)^2+\tfrac23(3M)^3+\tfrac13(3M)^3=36M^3 .
\end{align*}
It follows from $h=(v-w)/2$ that
$\|\D h\|_\infty\le(2+36)M^3/2=19M^3\le C_0M^3$.
\end{proof}

We shall integrate these equations along the characteristic curves of $E$. We also need the precise relation between the momentum and the separation between two neighboring characteristics.
\begin{lemma}\label{flow}
For $E(t,x)=u^2-u_x^2\in C([0,T^*);H^\infty)$. Let $$\partial_t\ph(t,x)=E(t,\ph(t,x)),\quad \ph(0,x)=x.$$ For every $t<T^*$, $\ph(t,\cdot)$ is an increasing diffeomorphism on $\R$. Here $J=\partial_x\ph$,
\begin{equation}\label{mass}
 J=\exp\left(\int_0^t E_x(\tau,\ph(\tau,x))\dd\tau\right),\quad
 m(t,\ph)J=m_0(x),\quad J_t=-2h(t,\ph)m_0(x).
\end{equation}
\end{lemma}
\begin{proof}
Fix $0<T<T^*$. By Sobolev embedding, both $E$ and $E_x$ are bounded and continuous on $[0,T]\times\R$. The characteristic equation has a unique solution satisfying
\[
 \ph(t,x)=x+\int_0^t E(\tau,\ph(\tau,x))\dd\tau .
\]
Differentiating $\varphi(t, x)$ with respect to  $x$ yields
\[
 J(t,x)=1+\int_0^t E_x(\tau,\ph(\tau,x))J(\tau,x)\dd\tau .
\]
Solving this linear equation yields the first formula in \eqref{mass}. In particular,
\[
 e^{-\int_0^t\|E_x(\tau)\|_{L^\infty}\dd\tau}
 \le J(t,x)\le e^{\int_0^t\|E_x(\tau)\|_{L^\infty}\dd\tau}.
\]
This establishes strict monotonicity. Moreover,
$|\ph(t,x)-x|\le\int_0^t\|E(\tau)\|_{L^\infty}\dd\tau$ holds uniformly for all $x$.
Hence $\ph(t,x)\to\pm\infty$ as $x\to\pm\infty$, respectively. The inverse function theorem now yields the first assertion.

By the chain rule, we obtain
\begin{align*}
 &\quad\frac {\dd}{\dd t}\{m(t,\ph(t,x))J(t,x)\}\\
 &=\big(m_t+Em_x\big)(t,\ph(t,x))J(t,x) +m(t,\ph(t,x))E_x(t,\ph(t,x))J(t,x)\\
 &=\big(m_t+\partial_x(Em)\big)(t,\ph(t,x))J(t,x)=0.
\end{align*}
At $t=0$, the product $m(t,\ph(t,x))J(t,x)$ equals $m_0(x)$. Hence
\[
 J_t(t,x)=2u_x(t,\ph(t,x))m(t,\ph(t,x))J(t,x)
 =-2h(t,\ph(t,x))m_0(x).
\]
Since $T<T^*$ is arbitrary, the proof is complete.
\end{proof}

For later use, integrating \eqref{mass} in time gives
\begin{equation}\label{Jint}
 J(t,x)=1-2m_0(x)\int_0^t h(\tau,\ph(\tau,x))\dd\tau .
\end{equation}
In particular, the sign of $m_0$ is needed only on those characteristics along which we wish to prove compression.
\section{Proof of Theorem~\ref{life}: finite-time blow-up}\label{sec:data}
\subsection{Construction and size of the data}
Following the profile construction in \cite{GCH}, choose an even function $\chi\in C_c^\infty((-2,2))$ satisfying $0\le\chi\le1$ and $\chi=1$ on $[-1,1]$. Set
\begin{align*}
&k(x)=\tfrac12\chi(x-5)+\tfrac12\chi(x+5)-\chi(x),
\\& \psi(x)=\int_0^x k(y)\dd y,\quad \Psi(x)=\int_{-\infty}^x\psi(y)\dd y.
\end{align*}
Indeed, the supports of the three terms defining $k$ are contained in $(3,7)$, $(-7,-3)$ and $(-2,2)$, respectively. Thus $\|k\|_\infty=1$ and $k=-1$ on $[-1,1]$. By translation invariance,
\[
 \int_\R k(x)\dd x=\tfrac12\int_\R\chi(x)\dd x+
 \tfrac12\int_\R\chi(x)\dd x-\int_\R\chi(x)\dd x=0.
\]
Since $k$ is even, $\psi$ is odd and, for $x\ge7$,
$\psi(x)=\int_0^7k(y)\dd y=\frac12\int_\R k(y)\dd y=0$.
By oddness, $\psi=0$ on $(-\infty,-7]$ and $\int_\R\psi=0$. It follows successively that $\Psi(x)=0$ for $x\le-7$ and for $x\ge7$. In particular, both primitives are smooth and compactly supported. For $|x|\le1$, we have $\psi(x)=\int_0^x(-1)\dd y=-x$.

Fix $3/2<s<5/2$ and set
\begin{equation}\label{scales}
\begin{cases}
 p_s=(5/2-s)^{-1}\in(1,\infty),\quad 0<\kappa<\min\{1,p_s-1\},
 \\
 \delta_n=n^{-\kappa},\quad q_n=(n\log n)^{-p_s}, \quad  \rho_n=\frac{nq_n}{\delta_n}+\frac{\delta_n}{n}.
\end{cases}
\end{equation}
We define the initial data
\begin{equation}\label{data}
 u_{0,n}(x)=\delta_n\psi(x)+nq_n^2\Psi(x/q_n).
\end{equation}
For the indicated range of $\kappa$, we have
\begin{align*}
 n\delta_n&=n^{1-\kappa}\longrightarrow\infty,\\
 \frac{nq_n}{\delta_n}
 &=n^{1+\kappa-p_s}(\log n)^{-p_s}\longrightarrow0,\\
 \frac{\delta_n}{n}&=n^{-1-\kappa}\longrightarrow0.
\end{align*}
In what follows, we use the constants
\[
 L_1=1+\|k\|_{L^\infty}+\|k'\|_{L^\infty}+\|\psi\|_{L^\infty},\quad
 L=L_2=2(L_1+\|\Psi\|_{L^\infty}),\quad L_0=2L.
\]
In particular, $L\ge L_1$. All estimates below hold for sufficiently large $n$, with constants independent of $n$. We first estimate the data pointwise.
\begin{lemma}\label{initial}
For $n\gg 1$,  we have
\begin{align*}
&\|v_{0,n}\|_{L^\infty}+\|u_{0,n}\|_{W^{1,\infty}}\le L_0\delta_n, \\
&\|v_{0,n}'\|_{L^\infty}\le n+L_1(\delta_n+nq_n)',\\
& \|h_{0,n}\|_{L^\infty}\le\delta_n+Lnq_n
\end{align*}
On $|x|\le q_n$, we also have
\begin{equation}\label{core}
 h_{0,n}(x)=\delta_n+nx,\qquad v_{0,n}'(x)=n-nx-\delta_n.
\end{equation}
\end{lemma}
\begin{proof}
Recalling that $\Psi'=\psi$ and $\psi'=k$, we differentiate \eqref{data} to obtain
\begin{align*}
 u_{0,n}'(x)&=\delta_n k(x)+nq_n^2q_n^{-1}\psi(x/q_n)
             =\delta_n k(x)+nq_n\psi(x/q_n),\\
 u_{0,n}''(x)&=\delta_n k'(x)+nk(x/q_n).
\end{align*}
Hence, since $h_{0,n}=-u_{0,n}'$ and $v_{0,n}=u_{0,n}-u_{0,n}'$, one has
\begin{align*}
 h_{0,n}(x)&=-\delta_n k(x)-nq_n\psi(x/q_n),\\
 v_{0,n}(x)&=\delta_n(\psi-k)(x)+nq_n^2\Psi(x/q_n)-nq_n\psi(x/q_n),\\
 v_{0,n}'(x)&=\delta_n(k-k')(x)+nq_n\psi(x/q_n)-nk(x/q_n).
\end{align*}
For $|x|\le q_n<1$, we have $k(x)=k(x/q_n)=-1$, $k'(x)=0$ and
$\psi(x/q_n)=-x/q_n$. Substituting these values yields
\[
 h_{0,n}(x)=\delta_n+nq_n\frac{x}{q_n},\qquad
 v_{0,n}'(x)=-\delta_n-nq_n\frac{x}{q_n}+n,
\]
which proves \eqref{core}.

For the global bounds, observe first that
\begin{align*}
 \|u_{0,n}\|_{L^\infty}&\le\delta_n\|\psi\|_{L^\infty}+nq_n^2\|\Psi\|_{L^\infty},\\
 \|u_{0,n}'\|_{L^\infty}&\le\delta_n+nq_n\|\psi\|_{L^\infty}.
\end{align*}
Since $\|v_{0,n}\|_{L^\infty}\le\|u_{0,n}\|_{L^\infty}+\|u_{0,n}'\|_{L^\infty}$, we obtain
\begin{align*}
 \|v_{0,n}\|_{L^\infty}+\|u_{0,n}\|_{W^{1,\infty}}
 &\le 2\delta_n(\|\psi\|_{L^\infty}+1)
      +2nq_n\|\psi\|_{L^\infty}+2nq_n^2\|\Psi\|_{L^\infty}\\
 &\le L\delta_n\left(1+\frac{nq_n}{\delta_n}(1+q_n)\right)
 \le L_0\delta_n .
\end{align*}
Finally,
\[
 \|v_{0,n}'\|_{L^\infty}
 \le\delta_n(\|k\|_{L^\infty}+\|k'\|_{L^\infty})+nq_n\|\psi\|_{L^\infty}+n
 \le n+L_1(\delta_n+nq_n).
\]
This complete the proof of this lemma.
\end{proof}

The preceding lemma gives $v_{0,n}'(0)=n-\delta_n$. We next verify that this large derivative is consistent with the smallness of $u_{0,n}$ in $H^s$.
\begin{lemma}\label{small}
Let $n\gg 1$. For $\sigma\ge0$, we have
$$\|v_{0,n}\|_{H^\sigma}=\|u_{0,n}\|_{H^{\sigma+1}}
\le C_\sigma(\delta_n+nq_n^{3/2-\sigma}).$$
In particular, $\|u_{0,n}\|_{H^s}\le C_s(\delta_n+1/\log n).$
\end{lemma}
\begin{proof}
Set $g_n(x)=nq_n^2\Psi(x/q_n)$. By changing variables $x=q_n y$ in the Fourier transform, we find
\begin{align*}
 \widehat g_n(\xi)
 &=\frac{nq_n^2}{\sqrt{2\pi}}\int_\R e^{-ix\xi}\Psi(x/q_n)\dd x=\frac{nq_n^3}{\sqrt{2\pi}}\int_\R e^{-iyq_n\xi}\Psi(y)\dd y
 =nq_n^3\widehat\Psi(q_n\xi).
\end{align*}
Changing variables once more, now with $\zeta=q_n\xi$, we have
\begin{align*}
 \|g_n\|_{H^{\sigma+1}}^2
 &=n^2q_n^6\int_\R(1+\xi^2)^{\sigma+1}|\widehat\Psi(q_n\xi)|^2\dd\xi\\
 &=n^2q_n^5\int_\R(1+\zeta^2/q_n^2)^{\sigma+1}
 |\widehat\Psi(\zeta)|^2\dd\zeta\\
 &=n^2q_n^{3-2\sigma}\int_\R(q_n^2+\zeta^2)^{\sigma+1}
 |\widehat\Psi(\zeta)|^2\dd\zeta\\
 &\le n^2q_n^{3-2\sigma}\|\Psi\|_{H^{\sigma+1}}^2 ,
\end{align*}
since $0<q_n<1$. Taking square roots and using \eqref{iso} yields
\[
 \|v_{0,n}\|_{H^\sigma}=\|u_{0,n}\|_{H^{\sigma+1}}
 \le\delta_n\|\psi\|_{H^{\sigma+1}}
 +nq_n^{3/2-\sigma}\|\Psi\|_{H^{\sigma+1}}.
\]
For $\sigma=s-1$, the exponent is $5/2-s$, and by the definition of $p_s$,
\[
 nq_n^{5/2-s}=n(n\log n)^{-p_s(5/2-s)}
 =n(n\log n)^{-1}=(\log n)^{-1}.
\]
The desired estimate follows.
\end{proof}
\subsection{Uniform control of the slope}
The next step is to propagate the bounds for $v_{0,n}$ and $h_{0,n}$ up to the time needed for the comparison argument. We set
\[
 C_0=\max\{10^4,10L_0\},\qquad C_1=8(C_0+2)L_0^3,\qquad T_n=(n\delta_n)^{-1}.
\]
Throughout the proof, $\ph_n$ denotes the flow associated with $u_n$. We work on the intersection of $[0,T_n)$ with the existence interval; no lower bound for $T_n^*$ is assumed.
\begin{lemma}\label{boot}
Let $n\gg 1$. For $0\le t<\min\{T_n,T_n^*\}$, we have
\[
 \|v_n(t)\|_{L^\infty}\le2L_0\delta_n,\qquad
 \|h_n(t)\|_{L^\infty}\le\delta_n^+:=\delta_n(1+C_1\rho_n).
\]
For $|x|\le q_n$, we also have
$h_n(t,\ph_n(t,x))\ge\delta_n^-:=\delta_n(1-C_1\rho_n)$.
\end{lemma}
\begin{proof}
Integrating \eqref{rv} along $\ph_n$ gives
\[
 v_n(t,\ph_n(t,x))=v_{0,n}(x)+\int_0^t R_{v_n}(\tau,\ph_n(\tau,x))\dd\tau .
\]
Taking the supremum over the initial point $x$ and using Lemmas~\ref{source} and \ref{flow}, we infer
\begin{equation}\label{vint}
 \|v_n(t)\|_{L^\infty}\le L_0\delta_n+2\int_0^t\|v_n(\tau)\|_\infty^3\dd\tau .
\end{equation}
Since $v_n$ is continuous in $H^1$, the function $t\mapsto\|v_n(t)\|_\infty$ is continuous. Its initial value is at most $L_0\delta_n$. If it attains $2L_0\delta_n$ at some time within the considered interval, let $t_0$ be the first such time. For $0\le\tau\le t_0$, the integrand in \eqref{vint} is bounded by $(2L_0\delta_n)^3$. Hence
\begin{align*}
 2L_0\delta_n&\le L_0\delta_n+2(2L_0\delta_n)^3t_0\le L_0\delta_n+16L_0^3\delta_n^3(n\delta_n)^{-1}
 =L_0\delta_n\left(1+16L_0^2\frac{\delta_n}{n}\right).
\end{align*}
Dividing by $L_0\delta_n$ yields a contradiction for all sufficiently large $n$.

We may now apply Lemma~\ref{source} to $h_n$. For every $x\in\R$,
\begin{align*}
 |h_n(t,\ph_n(t,x))-h_{0,n}(x)|
 &\le\int_0^t\|\D h_n(\tau)\|_{L^\infty}\dd\tau\le C_0(2L_0\delta_n)^3T_n
 =8C_0L_0^3\frac{\delta_n^2}{n}.
\end{align*}
In this formula, $\D$ is defined in terms of  the velocity $E_n$. The global estimate in Lemma~\ref{initial} yields
\[
 \|h_n(t)\|_{L^\infty}
 \le\delta_n+Lnq_n+8C_0L_0^3\delta_n^2/n
 \le\delta_n(1+C_1\rho_n).
\]
On the other hand, if $|x|\le q_n$, from \eqref{core} one has
\begin{align*}
 h_n(t,\ph_n(t,x))
 &\ge \delta_n+nx-8C_0L_0^3\delta_n^2/n\ge \delta_n-nq_n-8C_0L_0^3\delta_n^2/n
 \ge \delta_n(1-C_1\rho_n).
\end{align*}
In both estimates, we used $\delta_n\rho_n=nq_n+\delta_n^2/n$ and
$C_1\ge\max\{L,1,8C_0L_0^3\}$.
\end{proof}
\subsection{Two-sided lifespan bounds}
\begin{proposition}\label{bounds}
Let $n\gg 1$. Set $\clin=20L_0^2$, $K_n=C_1\delta_n^3$, and define
\begin{align*}
 n_n^-&=n-\delta_n-2nq_n,& n_n^+&=n+L(\delta_n+nq_n),\\
 a_n^-&=2\delta_n^--\clin\delta_n^2/n_n^-,& a_n^+&=2\delta_n^+,\qquad
 d_n^\pm=\sqrt{K_n/a_n^\pm}.
\end{align*}
Then $a_n^\pm>0$, $n_n^->d_n^-$ and
\begin{equation}\label{times}
 T_n^-:=\frac1{a_n^+(n_n^++d_n^+)}
 \le T_n^*\le T_n^+:=\frac1{a_n^-(n_n^--d_n^-)}.
\end{equation}
\end{proposition}
\begin{proof}
We first derive the equation to be used in both comparisons. For a fixed $x$, define
\begin{gather*}
 V_n(t,x)=v_n(t,\ph_n(t,x)),\quad H_n(t,x)=h_n(t,\ph_n(t,x)),\\
 W_n(t,x)=(\partial_xv_n)(t,\ph_n(t,x)).
\end{gather*}
Since $m_n=v_n+\partial_xv_n$, it follows from \eqref{eq} and \eqref{Ex} that
\begin{align*}
 \frac {\dd}{\dd t}(V_n+W_n)
 &=\big(\partial_t m_n+E_n\partial_xm_n\big)(t,\ph_n(t,x))\\
 &=-\big((\partial_xE_n)m_n\big)(t,\ph_n(t,x))\\
 &=2H_n(V_n+W_n)^2\\
 &=2H_nW_n^2+4H_nV_nW_n+2H_nV_n^2.
\end{align*}
By \eqref{rv}, $V_n'=R_{v_n}(t,\ph_n(t,x))$. Subtracting, we obtain
\begin{equation}\label{ric}
 W_n'=2H_n W_n^2+b_nW_n+f_n,
\end{equation}
where
\[
 b_n=4H_nV_n,\qquad f_n=2H_nV_n^2-R_{v_n}(t,\ph_n(t,x)).
\]
 Set $M_n=2L_0\delta_n$. For $t<\min\{T_n,T_n^*\}$, Lemma~\ref{boot} yields $|V_n|\le M_n$ and $|H_n|\le\delta_n^+\le2\delta_n$ for all sufficiently large $n$. In particular, since $L_0\ge1$,
\begin{align*}
 |b_n|&\le 4(2\delta_n)(2L_0\delta_n)
 =16L_0\delta_n^2\le\clin\delta_n^2,\\
 |f_n|&\le2(2M_n)M_n^2+2M_n^3=48L_0^3\delta_n^3\le8(C_0+2)L_0^3\delta_n^3=K_n.
\end{align*}
Here we used  $|H_n|\le2M_n$ and the bound for $R_{v_n}$ in Lemma~\ref{source}. These estimates are uniform with respect to the initial point $x$.

\medskip\noindent\textit{Upper bound for the lifespan.} By the definitions of the parameters and the fact that $\rho_n\to0$, we have
\[
 \frac{a_n^-}{2\delta_n}\to1,\qquad \frac{n_n^-}{n}\to1,\qquad \frac{d_n^-}{n}\to0.
\]
Indeed, $\delta_n^-/\delta_n=1-C_1\rho_n\to1$, the correction $\clin\delta_n^2/n_n^-$ divided by $\delta_n$ tends to zero, and $d_n^-=\sqrt{K_n/a_n^-}=O(\delta_n)$. Thus
\[
 T_n^+=\frac1{a_n^-(n_n^--d_n^-)}\sim\frac1{2n\delta_n}<T_n=\frac1{n\delta_n}
\]
for all sufficiently large $n$. Consequently, Lemma~\ref{boot} and \eqref{ric} are valid for $0\le t<\min\{T_n^*,T_n^+\}$.

Fix any label $|x|\le q_n$ and set $X_n(t)=W_n(t,x)$. By \eqref{core},
\[
 X_n(0)=v_{0,n}'(x)=n-nx-\delta_n\ge n-nq_n-\delta_n= n_n^-+nq_n.
\]
As long as $X_n\geq n_n^-$, we have $X'_n>0$ for sufficiently large $n$. The lower bound $h_n(t,\varphi_n(t,x))\ge\delta_n^-$ together with the coefficient estimates above implies
\begin{align*}
 X_n'&\ge2\delta_n^-X_n^2-\clin\delta_n^2X_n-K_n\\
 &\ge\left(2\delta_n^--\frac{\clin\delta_n^2}{n_n^-}\right)X_n^2-K_n\\
 &=a_n^-X_n^2-K_n=a_n^-\bigl(X_n^2-(d_n^-)^2\bigr).
\end{align*}
The second inequality follows from $X_n\le X_n^2/n_n^-$ whenever $X_n\ge n_n^->0$.
Since $n_n^->d_n^-$, the right-hand side at $X_n=n_n^-$ satisfies
$a_n^-((n_n^-)^2-(d_n^-)^2)>0$. To verify that the inequality $X_n\ge n_n^-$ persists, observe that
$X_n(0)-n_n^-\ge nq_n>0$. If there is a first time $\tau$ such that $X_n(\tau)=n_n^-$, then
\[
 X_n'(\tau)=\lim_{\epsilon\downarrow0}
 \frac{X_n(\tau)-X_n(\tau-\epsilon)}{\epsilon}\le0.
\]
The strict inequality obtained above yields a contradiction. Thus $X_n(t)>n_n^-$ for all $0\le t<\min\{T_n^*,T_n^+\}$.

We next integrate the differential inequality.
For every $X_n\ge d_n^-$,
\[
 X_n^2-(d_n^-)^2-(X_n-d_n^-)^2=2d_n^-(X_n-d_n^-)\ge0,
\]
so $X_n'\ge a_n^-(X_n-d_n^-)^2$. Let $Z_n$ solve
\[
 Z_n'=a_n^-(Z_n-d_n^-)^2,\qquad Z_n(0)=X_n(0).
\]
Set $\widetilde Z_n=Z_n-d_n^-$. Then
\[
 \widetilde Z_n'=a_n^-\widetilde Z_n^2,\qquad
 \frac {\dd}{\dd t}\frac1{\widetilde Z_n}=-a_n^- .
\]
Integration from $0$ to $t$ and inverting, we have
\[
 \frac1{\widetilde Z_n(t)}=\frac1{X_n(0)-d_n^-}-a_n^-t,\qquad
 Z_n(t)=d_n^-+\frac{X_n(0)-d_n^-}{1-a_n^-(X_n(0)-d_n^-)t}.
\]
The right-hand side becomes unbounded at
\[
 \tau_n(x)=\frac1{a_n^-(X_n(0)-d_n^-)}
 \le\frac1{a_n^-(n_n^--d_n^-)}=T_n^+ .
\]
For $t<\min\{T_n^*,\tau_n(x)\}$, we have $X_n(t)-d_n^->0$, whence
\[
 \frac{d}{dt}\frac1{X_n(t)-d_n^-}
 =-\frac{X_n'(t)}{(X_n(t)-d_n^-)^2}\le-a_n^- .
\]
Consequently,
\[
 0<\frac1{X_n(t)-d_n^-}
 \le\frac1{X_n(0)-d_n^-}-a_n^-t=\frac1{Z_n(t)-d_n^-}.
\]
Taking reciprocals yields $X_n(t)\ge Z_n(t)$. If $T_n^*>\tau_n(x)$, then the solution would remain smooth on the closed interval $[0,\tau_n(x)]$, whereas $X_n(t)\to+\infty$ as $t\uparrow\tau_n(x)$. This contradiction shows that $T_n^*\le\tau_n(x)\le T_n^+$.

\medskip
\noindent\textit{Lower bound for the lifespan.}
By Lemma~\ref{initial} and $L_1\le L$, for every $x\in\R$, we have
\[
 |W_n(0,x)|=|v_{0,n}'(x)|\le n+L_1(\delta_n+nq_n)
 \le n+L(\delta_n+nq_n)=n_n^+.
\]
Since $a_n^+\ge 2\delta_n$ and $n_n^+\ge n$, we have
$T_n^-\le (2n\delta_n)^{-1}<T_n$.
Thus Lemma~\ref{boot} applies for all $0\le t<\min\{T_n^*,T_n^-\}$.
By the definitions of $d_n^+$ and $K_n$, we have
$a_n^+(d_n^+)^2=K_n$ and
\[
  2a_n^+d_n^+=2\sqrt{a_n^+K_n}
  \ge 2\sqrt{2C_1}\,\delta_n^2
  \ge \clin\delta_n^2,
\]
where the last inequality follows from
$2\sqrt{2C_1}=8\sqrt{C_0+2}\,L_0^{3/2}
\ge 8\sqrt{10}\,L_0^2>20L_0^2=\clin$.
Using $|h_n|\le\delta_n^+$ in \eqref{ric} and the preceding coefficient bounds, we obtain
\[
 |W_n'|\le a_n^+|W_n|^2+\clin\delta_n^2|W_n|+K_n
 \le a_n^+(|W_n|+d_n^+)^2.
\]
Fix $x\in\R$. The fundamental theorem of calculus yields
\[
 W_n(t,x)=W_n(0,x)+\int_0^t W_n'(\tau,x)\dd\tau .
\]
Integrating and taking absolute values, we obtain
\begin{align*}
 |W_n(t,x)|+d_n^+
 &\le |W_n(0,x)|+d_n^++\int_0^t|W_n'(\tau,x)|\dd\tau\\
 &\le n_n^++d_n^++a_n^+\int_0^t(|W_n(\tau,x)|+d_n^+)^2\dd\tau=:F_n(t,x).
\end{align*}
This estimate holds regardless of the sign of $W_n$. The integrand is continuous, and $F_n(t,x)\ge F_n(0,x)=n_n^++d_n^+>0$. Hence
\begin{align*}
 \partial_tF_n(t,x)
 &=a_n^+(|W_n(t,x)|+d_n^+)^2\le a_n^+F_n(t,x)^2,\\
 \partial_t\left(\frac1{F_n(t,x)}\right)
 &=-\frac{\partial_tF_n(t,x)}{F_n(t,x)^2}\ge-a_n^+.
\end{align*}
It follows that
\begin{align*}
 \frac1{F_n(t,x)}
 &\ge\frac1{F_n(0,x)}-a_n^+t=\frac{1-a_n^+(n_n^++d_n^+)t}{n_n^++d_n^+}
 =\frac{1-t/T_n^-}{n_n^++d_n^+}>0.
\end{align*}
Thus, for every $x$ and all $t<\min\{T_n^*,T_n^-\}$, we have
\[
 |W_n(t,x)|\le F_n(t,x)-d_n^+
 \le\frac{n_n^++d_n^+}{1-t/T_n^-}-d_n^+=:Y_n(t).
\]
Since $x\mapsto\ph_n(t,x)$ is surjective, the preceding estimate yields
\[
 \|\partial_xv_n(t)\|_{L^\infty}
 =\sup_{x\in\R}|(\partial_xv_n)(t,\ph_n(t,x))|\le Y_n(t).
\]
Suppose $T_n^*<T_n^-$. Then $1-T_n^*/T_n^->0$. By the monotonicity of $Y_n$ and Lemma~\ref{boot},
\begin{align*}
 \sup_{0\le t<T_n^*}\|m_n(t)\|_{L^\infty}
 &\le\sup_{0\le t<T_n^*}\big(\|v_n(t)\|_{L^\infty}+
                 \|\partial_xv_n(t)\|_{L^\infty}\big)\\
 &\le2L_0\delta_n+\frac{n_n^++d_n^+}{1-T_n^*/T_n^-}-d_n^+<\infty.
\end{align*}
This contradicts Lemma~\ref{cont}, so we conclude that $T_n^-\le T_n^*$.

\end{proof}

It remains to compare the two times in \eqref{times}. We keep track of the error in this comparison, since in the proof of Theorem~\ref{infl} we will take $t$ close to $T_n^-$.

\begin{proof}[Proof of Theorem~\ref{life}]
Let
\[
 \lambda_n^+=a_n^+(n_n^++d_n^+),\qquad
 \lambda_n^-=a_n^-(n_n^--d_n^-).
\]
In this notation, $T_n^-=1/\lambda_n^+$ and $T_n^+=1/\lambda_n^-$. Since $a_n^+>a_n^->0$ and $n_n^++d_n^+>n_n^--d_n^->0$, we have $0<\lambda_n^-<\lambda_n^+$. We claim that
\begin{equation}\label{lambda}
 \left|\frac{\lambda_n^\pm}{2n\delta_n}-1\right|\le C\rho_n,
 \qquad 0<1-\frac{\lambda_n^-}{\lambda_n^+}\le C\rho_n.
\end{equation}
Indeed, by the definitions of $n_n^\pm$,
\[
 \frac{n_n^+}{n}-1=L\left(\frac{\delta_n}{n}+q_n\right),\qquad
 1-\frac{n_n^-}{n}=\frac{\delta_n}{n}+2q_n.
\]
Both right-hand sides are bounded by $C\rho_n$, since $q_n\le nq_n/\delta_n$. In particular, $n_n^-\ge n/2$ for all sufficiently  large $n$. Next,
\begin{align*}
 \frac{a_n^+}{2\delta_n}&=1+C_1\rho_n,\\
 \frac{a_n^-}{2\delta_n}
 &=1-C_1\rho_n-\frac{\clin\delta_n}{2n_n^-}.
\end{align*}
The last term satisfies $0<\clin\delta_n/(2n_n^-)\le\clin\delta_n/n\le\clin\rho_n$. Thus $a_n^\pm\ge\delta_n$ for sufficiently large $n$, and
\[
 0<\frac{d_n^\pm}{n}
 =\frac1n\left(\frac{C_1\delta_n^3}{a_n^\pm}\right)^{1/2}
 \le\sqrt{C_1}\frac{\delta_n}{n}\le\sqrt{C_1}\rho_n.
\]
Set $A_n^\pm=a_n^\pm/(2\delta_n)-1$ and
$B_n^\pm=(n_n^\pm\pm d_n^\pm)/n-1$, we obtain
\begin{align*}
 e_n^\pm:=\frac{\lambda_n^\pm}{2n\delta_n}-1
 &=(1+A_n^\pm)(1+B_n^\pm)-1=A_n^\pm+B_n^\pm+A_n^\pm B_n^\pm .
\end{align*}
Consequently, $|e_n^\pm|\le C(\rho_n+\rho_n^2)\le C'\rho_n$. For sufficiently large $n$, we have $|e_n^\pm|\le1/2$, whence
\[
 0<1-\frac{\lambda_n^-}{\lambda_n^+}
 =\frac{e_n^+-e_n^-}{1+e_n^+}
 \le2(|e_n^+|+|e_n^-|)\le C\rho_n.
\]
This proves \eqref{lambda}. Taking reciprocals, we find
\[
 \left|2n\delta_n T_n^\mp-1\right|
 =\left|\frac1{1+e_n^\pm}-1\right|
 =\frac{|e_n^\pm|}{|1+e_n^\pm|}\le C\rho_n .
\]
Proposition~\ref{bounds} therefore yields
\[
 1-C\rho_n\le 2n\delta_n T_n^-\le2n\delta_n T_n^*
 \le2n\delta_n T_n^+\le1+C\rho_n.
\]
In particular, $T_n^*<\infty$ and $T_n^*\sim n^{\kappa-1}/2\to0$. By Lemma~\ref{cont}, the momentum becomes unbounded as the maximal time is approached, in the sense of the indicated limsup. Since $\|u_n(t)\|_{L^\infty}\le2L_0\delta_n$ for $t<T_n^*\le T_n^+<T_n$, it follows from $\partial^2_xu_{n}=u_n-m_n$ that
\[
 \limsup_{t\uparrow T_n^*}\|\partial_x^2 u_n(t)\|_{L^\infty}=\infty.
\]
This completes the proof.
\end{proof}

\section{Proof of Theorem~\ref{infl}: norm inflation}\label{sec:infl}
Theorem~\ref{life} provides a time interval on which the solution remains smooth. To prove Theorem~\ref{infl}, we need to estimate the $H^s$ norm at a time strictly inside this interval. For this purpose, we track the two characteristics emanating from $-q_n$ and $q_n$. We first estimate their separation, and then the difference of the values of $v_n$ at their endpoints.

\subsection{Compression of the characteristic flow}
For $0\le t<T_n^-$, set
\[
 a(t)=\ph_n(t,-q_n),\qquad b(t)=\ph_n(t,q_n),\qquad
 I_n(t)=[a(t),b(t)].
\]
We suppress the dependence of the two endpoints on $n$. Let
\[
 \ell_n(t)=b(t)-a(t),\qquad D_n(t)=v_n(t,b(t))-v_n(t,a(t)).
\]
Since $J_n=\partial_x\ph_n>0$, we have $a(t)<b(t)$. At $t=0$, \eqref{core} yields
\begin{align*}
 D_n(0)&=\int_{-q_n}^{q_n}(n-nx-\delta_n)\dd x=2q_n(n-\delta_n)-\frac n2\big(q_n^2-(-q_n)^2\big)
 =2q_n(n-\delta_n).
\end{align*}
The following lemma shows that $D_n(t)$ preserves its leading term even when $\ell_n(t)$ is much smaller than $\ell_n(0)$.
\begin{lemma}\label{compress}
Let $n\gg 1$. Uniformly for $0\le t<T_n^-$ and $|x|\le q_n$,
\[
 J_n(t,x)=1-2n\delta_n t+O(\rho_n),\qquad
 D_n(t)=2nq_n(1+O(\rho_n)).
\]
In particular, if $\eta_n\to0$ and $0<\rho_n=o(\eta_n)$, for $t_n=(1-\eta_n)T_n^-$ we have
  $$\ell_n(t_n)=2q_n\eta_n(1+o(1)).$$
\end{lemma}
\begin{proof}
We start with the initial momentum. For $|x|\le q_n$, Lemma~\ref{initial} and \eqref{core} yield
\begin{align*}
 m_{0,n}(x)&=v_{0,n}(x)+v_{0,n}'(x)
 =v_{0,n}(x)+n-nx-\delta_n,\\
 |m_{0,n}(x)-n|&\le nq_n+(1+L_0)\delta_n .
\end{align*}
Set $\mu_n(x)=m_{0,n}(x)/n-1$. Then
\[
 |\mu_n(x)|\le q_n+(1+L_0)\delta_n/n\le C\rho_n.
\]
On the same interval of labels, define
\[
 \theta_n(t,x)=\frac{h_n(t,\ph_n(t,x))}{\delta_n}-1.
\]
Since $t<T_n^-\le T_n^*$ and $T_n^-<T_n$, both estimates in Lemma~\ref{boot} apply and yield
\[
 -C_1\rho_n\le\theta_n(t,x)\le C_1\rho_n .
\]
In particular, $m_{0,n}(x)\ge n/2$ and $h_n(t,\ph_n(t,x))\ge\delta_n/2$ for all sufficiently large $n$. It follows from \eqref{mass} that $\partial_tJ_n<0$ on this set. Since $J_n(0,x)=1$ and the flow is a diffeomorphism, we have
\begin{equation}\label{short}
 0<J_n(t,x)\le1,\qquad
 0<\ell_n(t)=\int_{-q_n}^{q_n}J_n(t,x)\dd x\le2q_n .
\end{equation}

Substituting the expressions for the two factors into \eqref{Jint} yields
\begin{align*}
 J_n(t,x)
 &=1-2n\delta_n(1+\mu_n(x))\int_0^t(1+\theta_n(\tau,x))\dd\tau\\
 &=1-2n\delta_n t-2n\delta_n t\mu_n(x)-2n\delta_n(1+\mu_n(x))\int_0^t\theta_n(\tau,x)\dd\tau .
\end{align*}
As $2n\delta_n t\le2n\delta_n T_n^-\le1$, this implies
\begin{align*}
 |J_n(t,x)-(1-2n\delta_n t)|
 &\le 2n\delta_n t\big(|\mu_n(x)|+(1+|\mu_n(x)|)C_1\rho_n\big)\le C\rho_n.
\end{align*}
The constant $C$ is independent of $x$ and $t$. Integrating over the initial interval and using \eqref{short}, we conclude that
\begin{equation}\label{length}
 \left|\frac{\ell_n(t)}{2q_n}-(1-2n\delta_n t)\right|\le C\rho_n .
\end{equation}

We next estimate $D_n(t)$. Since $\partial_xv_n=m_n-v_n$, by the fundamental theorem of calculus, we have
\begin{align*}
 D_n(t)&=\int_{a(t)}^{b(t)}\partial_yv_n(t,y)\dd y=\int_{a(t)}^{b(t)}m_n(t,y)\dd y-\int_{a(t)}^{b(t)}v_n(t,y)\dd y .
\end{align*}
In the first integral, set $y=\ph_n(t,x)$. The limits of integration become $-q_n$ and $q_n$, and $\dd y=J_n(t,x)\dd x$. By \eqref{mass},
\begin{align*}
 \int_{a(t)}^{b(t)}m_n(t,y)\dd y
 &=\int_{-q_n}^{q_n}m_n(t,\ph_n(t,x))J_n(t,x)\dd x\\
 &=\int_{-q_n}^{q_n}m_{0,n}(x)\dd x=2nq_n+n\int_{-q_n}^{q_n}\mu_n(x)\dd x .
\end{align*}
For the second integral, using Lemma \ref{boot} and \eqref{short} yield
\begin{align*}
 \left|\int_{a(t)}^{b(t)}v_n(t,y)\dd y\right|
 \le\ell_n(t)\|v_n(t)\|_{L^\infty}\le4L_0q_n\delta_n .
\end{align*}
Combining the last three estimates and dividing by $2nq_n$, we obtain
\begin{align*}
 \left|\frac{D_n(t)}{2nq_n}-1\right|
 &\le \frac1{2q_n}\int_{-q_n}^{q_n}|\mu_n(x)|\dd x
       +2L_0\frac{\delta_n}{n}\le C\rho_n .
\end{align*}
In particular, $D_n(t)\ge nq_n$ for all sufficiently large $n$, uniformly for $t<T_n^-$.

It remains to evaluate \eqref{length} at $t_n$. Since $2n\delta_n T_n^-=1+O(\rho_n)$, we have
\begin{align*}
 1-2n\delta_n t_n
 &=1-(1-\eta_n)2n\delta_n T_n^-\\
 &=\eta_n+(1-\eta_n)(1-2n\delta_n T_n^-)
 =\eta_n+O(\rho_n).
\end{align*}
It follows that
\[
 \left|\frac{\ell_n(t_n)}{2q_n\eta_n}-1\right|
 \le C\frac{\rho_n}{\eta_n}\longrightarrow0 .
\]
This proves the last assertion.
\end{proof}

\subsection{A two-point estimate}
In view of Lemma~\ref{compress}, we need an estimate for the difference of two values of $v_n$ in terms of their distance.
We give the Fourier argument below.
\begin{lemma}\label{two}
If $1/2<r<3/2$, then every $f\in H^r(\R)$ has a continuous representative satisfying
\[
 |f(b)-f(a)|\le C_r|b-a|^{r-1/2}\|f\|_{H^r}.
\]
\end{lemma}
\begin{proof}
First, since $r>1/2$, we have
\[
 \int_\R(1+\xi^2)^{-r}\dd\xi
 \le2+2\int_1^\infty\xi^{-2r}\dd\xi=2+\frac{2}{2r-1}<\infty.
\]
It follows by the Cauchy--Schwarz inequality that
\begin{align*}
 \int_\R|\widehat f(\xi)|\dd\xi
 &=\int_\R(1+\xi^2)^{-r/2}(1+\xi^2)^{r/2}|\widehat f(\xi)|\dd\xi\\
 &\le\left(\int_\R(1+\xi^2)^{-r}\dd\xi\right)^{1/2}\|f\|_{H^r}.
\end{align*}
Thus the inverse Fourier integral defines a continuous representative of $f$.
We may assume $b>a$ and set $d=b-a$. Fourier inversion gives
\[
 f(b)-f(a)=\frac1{\sqrt{2\pi}}\int_\R
 e^{ia\xi}(e^{id\xi}-1)\widehat f(\xi)\dd\xi .
\]
Applying the Cauchy--Schwarz inequality once more yields
\begin{align*}
 2\pi|f(b)-f(a)|^2
 &\le\left(\int_\R\frac{|e^{id\xi}-1|^2}{(1+\xi^2)^r}\dd\xi\right)
 \int_\R(1+\xi^2)^r|\widehat f(\xi)|^2\dd\xi\\
 &\le\|f\|_{H^r}^2\int_\R |e^{id\xi}-1|^2|\xi|^{-2r}\dd\xi .
\end{align*}
Setting $z=d\xi$, we obtain
\[
 \int_\R |e^{id\xi}-1|^2|\xi|^{-2r}\dd\xi
 =d^{2r-1}\int_\R |e^{iz}-1|^2|z|^{-2r}\dd z.
\]
The elementary identity $e^{iz}-1=\int_0^z i e^{iy}\dd y$ yields
$|e^{iz}-1|\le |z|$. Together with $|e^{iz}-1|\le2$ implies
\begin{align*}
 \int_\R |e^{iz}-1|^2|z|^{-2r}\dd z
 &\le2\int_0^1 z^{2-2r}\dd z+8\int_1^\infty z^{-2r}\dd z=\frac2{3-2r}+\frac8{2r-1}.
\end{align*}
Both terms are finite for $1/2<r<3/2$. Taking square roots completes the proof of the lemma. The case $a=b$ is trivial, and interchanging $a$ and $b$ handles $a>b$.
\end{proof}

\subsection{Choice of the observation time and proof of norm inflation}
We now apply the last two lemmas with $r_s=s-1$. The condition $3/2<s<5/2$ yields exactly the range of exponents in Lemma~\ref{two}.
\begin{proof}[Proof of Theorem~\ref{infl}]
Fix $s$ and $\kappa$ as in \eqref{scales}. Let
\[
 r_s=s-1,\qquad \alpha_s=r_s-\tfrac12=s-\tfrac32,\qquad
 \beta_s>\frac1{\alpha_s},\qquad \eta_n=(\log n)^{-\beta_s}.
\]
We first verify that $\eta_n$ satisfies the hypothesis of Lemma~\ref{compress}. Indeed,
\begin{align*}
 \frac{\rho_n}{\eta_n}
 &=\left(\frac{nq_n}{\delta_n}+\frac{\delta_n}{n}\right)(\log n)^{\beta_s}=n^{-(p_s-1-\kappa)}(\log n)^{\beta_s-p_s}
   +n^{-(1+\kappa)}(\log n)^{\beta_s} .
\end{align*}
Since $p_s-1-\kappa>0$ and $1+\kappa>0$, both terms tend to zero. For all sufficiently large $n$, we have $0<\eta_n<1$. Therefore, the time
\[
 t_n=(1-\eta_n)T_n^-
\]
satisfies $0<t_n<T_n^-\le T_n^*$, and Theorem~\ref{life} yields
\[
 0<t_n\le\frac{1+C\rho_n}{2n\delta_n}
 =\tfrac12(1+C\rho_n)n^{\kappa-1}\longrightarrow0.
\]
In particular, the solution remains smooth on the closed interval $[0,t_n]$.

At this time, Lemma~\ref{compress} yields, after increasing $n$ if necessary,
\[
 D_n(t_n)\ge nq_n,\qquad 0<\ell_n(t_n)\le 3q_n\eta_n.
\]
On the other hand, applying Lemma~\ref{two} to $f=v_n(t_n,\cdot)$ gives
\begin{align*}
 D_n(t_n)
 &=|v_n(t_n,b(t_n))-v_n(t_n,a(t_n))|\\
 &\le C_s|b(t_n)-a(t_n)|^{r-1/2}\|v_n(t_n)\|_{H^{r_s}}\\
 &= C_s\ell_n(t_n)^{\alpha_s}\|u_n(t_n)\|_{H^s},
\end{align*}
where the last equality follows from \eqref{iso}. Since $\alpha>0$, dividing by $C_r\ell_n(t_n)^\alpha$ yields
\begin{align*}
 \|u_n(t_n)\|_{H^s}
 &\ge\frac{D_n(t_n)}{C_s\ell_n(t_n)^{\alpha_s}}
 \ge\frac{nq_n}{C_s(3q_n\eta_n)^{\alpha_s}}=\frac{3^{-\alpha_s}}{C_s}nq_n^{1-\alpha_s}\eta_n^{-\alpha_s}.
\end{align*}
Observe that $1-\alpha_s=5/2-s=1/p_s$. Thus
\[
 nq_n^{1-\alpha_s}=n\big((n\log n)^{-p_s}\big)^{1/p_s}
 =\frac1{\log n},\qquad \eta_n^{-\alpha_s}=(\log n)^{\alpha_s\beta_s}.
\]
We conclude that
\begin{equation}\label{growth}
 \|u_n(t_n)\|_{H^s}\ge c_s(\log n)^{\alpha_s\beta_s-1}\longrightarrow\infty,
\end{equation}
since $\alpha_s\beta_s>1$. On the other hand, Lemma~\ref{small} yields
\[
 \|u_{0,n}\|_{H^s}\le C_s\left(n^{-\kappa}+\frac1{\log n}\right)
 \longrightarrow0 .
\]
Given $\varepsilon>0$, we may consequently choose the same integer $n$ sufficiently large such that
\[
 C_s\left(n^{-\kappa}+\frac1{\log n}\right)\le\varepsilon,\quad
 t_n<\varepsilon,\quad c_s(\log n)^{\alpha_s\beta_s-1}>\varepsilon^{-1}.
\]
 Set $u_0=u_{0,n}$, $u=u_n$ and $T_0=t_n$. By construction, $u_0$ is real-valued and belongs to $C_c^\infty(\R)$. Since $T_0<T_n^*$, Lemma~\ref{cont} yields $u\in C([0,T_0];H^\infty)$. The required inequalities now follow from the choice of $n$ and \eqref{growth}.
\end{proof}

\section*{Declarations}
\noindent\textbf{Data availability.} No data were used in this research.

\noindent\textbf{Conflict of interest.} The authors declare that they have no conflict of interest.
\section*{Acknowledgements}
J. Li was supported by the National Natural Science Foundation of China (12661048), Ganpo
Talents Project of Jiangxi Province (gpyc20240069) and Natural Science Foundation of Jiangxi
Province (20252BAC210004 and 20252BAC240186). X. Wu was supported by the Natural Science Foundation of Henan Province (252300421774). S. Zhang was supported by the Science
and Technology Research Project of Jiangxi Provincial Department of Education (GJJ2401103)
and Special Project for the Training of Early-Career Young Scientific and Technological Talents
in Jiangxi Province (20252BEJ730255).

\end{document}